\documentclass[11pt]{article}

\usepackage[margin=1.1in]{geometry}
\usepackage{amsmath,amssymb,amsthm,mathtools}
\usepackage{xcolor}
\usepackage{hyperref}

\newtheorem{theorem}{Theorem}
\newtheorem{corollary}[theorem]{Corollary}
\newtheorem{lemma}[theorem]{Lemma}
\newtheorem{proposition}[theorem]{Proposition}
\theoremstyle{remark}
\newtheorem{remark}[theorem]{Remark}

\newcommand{\R}{\mathbb{R}}
\newcommand{\E}{\mathbb{E}}
\newcommand{\Id}{\mathrm{Id}}
\newcommand{\cx}{\le_{\mathrm{cx}}}
\newcommand{\Law}{\mathrm{Law}}
\newcommand{\F}{\mathcal{F}}

\DeclareMathOperator{\tr}{tr}

\title{Convex-order Minorants and    \\ Gaussian Correlation Inequalities}
\author{Thomas~A.~Courtade\\University of California, Berkeley}
\date{\today}

\begin{document}
\maketitle

\begin{abstract}
%We establish the following information-theoretic inequality:   any centered probability measures $\mu_1,\dots,\mu_m$ on $\R^n$ admit a common minorant $\omega$ in the convex order satisfying $D(\omega\|\gamma_{\Sigma_0})\le\sum_iD(\mu_i\|\gamma_{\Sigma_i})$, where $\gamma_\Sigma$ is the centered Gaussian measure with covariance $\Sigma$ and $\Sigma_0\preceq\Sigma_i$ for each $i$. By the Gibbs variational principle this yields a tilted Gaussian correlation inequality for centered log-concave functions, $\prod_i\int g_i\,d\gamma_{\Sigma_i}\le\inf_{c}\int\prod_ig_i\,e^{\langle c,x\rangle}d\gamma_{\Sigma_0}$, which  contains the Gaussian correlation inequality for centered convex sets of Nakamura and Tsuji, including its version with general covariances, and hence Royen's inequality for symmetric convex sets. The proof is stochastic: the F\"ollmer martingales of the $\mu_i$ are driven by nonlinearly coupled Brownian motions sharing a common component and the minorant is the projection onto that component.  By repeating the stochastic argument with  Brenier martingales of the $\mu_i$ instead of F\"ollmer martingales, we obtain the analogous inequality for  Wasserstein distances of order 2.
%

We prove that any centered probability measures $\mu_1,\dots,\mu_m$ on $\mathbb R^n$
admit a common minorant $\omega$ in the convex order with
$D(\omega\|\gamma_{\Sigma_0})\le\sum_i D(\mu_i\|\gamma_{\Sigma_i})$, whenever
$\Sigma_0\preceq\Sigma_i$ for each $i$; here $D(\cdot\|\cdot)$ is relative entropy and $\gamma_\Sigma$ is the centered Gaussian
measure with covariance $\Sigma$. By the
Gibbs variational principle this yields a tilted Gaussian correlation inequality for
centered log-concave functions,
$\prod_i\int g_i\,d\gamma_{\Sigma_i}\le\inf_c\int\prod_i g_i\,e^{\langle c,x\rangle}d\gamma_{\Sigma_0}$,
which contains the Gaussian correlation inequality for centered convex sets of
Nakamura and Tsuji, and hence Royen's inequality for symmetric convex sets. The proof is stochastic: the F\"ollmer processes of the $\mu_i$ are driven by
nonlinearly coupled Brownian motions sharing a common component, and $\omega$ is the
law of the projection onto that component. Running the same argument with  Bass 
martingales generated by Brenier maps gives the analogous inequality for quadratic
Wasserstein distances. A consequence is that
$\mathbb E\,d(Z,\bigcap_iK_i)^2\le\sum_i\mathbb E\,d(Z,K_i)^2$ for a standard Gaussian
vector $Z$ and any closed convex sets $K_i$ whose Gaussian projection barycenters vanish (e.g., symmetric convex sets).  This motivates the study of  $\mathbb{E} \,d(Z,K)^2$, which   we call the \emph{Gaussian codimension} of $K$; it enjoys many properties parallel to those of Gaussian measure. As an application, we show that Rothvoss's algorithm for constructive discrepancy minimization in convex sets  succeeds under a Gaussian codimension hypothesis instead of a Gaussian measure hypothesis, thus extending the result to certain thin (Gaussian measure-zero) sets.

\end{abstract}

\section{Main Results}

Throughout, $\gamma_\Sigma$ is the centered Gaussian measure on $\R^n$ with symmetric positive definite covariance matrix $\Sigma$, and $\gamma:=\gamma_{\Id}$ is the standard Gaussian measure. $D(\cdot\|\cdot)$ is relative entropy, $\preceq$ is the Loewner order, $M^*$ is the transpose of a matrix $M$, and $\|\cdot\|$ and $\|\cdot\|_{\mathrm{op}}$ denote the Hilbert--Schmidt and operator norms. For probability measures $\nu,\mu$ on $\R^n$ with finite first moments, we write $\nu\cx\mu$ if $\int\varphi\,d\nu\le\int\varphi\,d\mu$ for every convex $\varphi:\R^n\to\R$. Equivalently it suffices to test $\varphi$ that are maxima of finitely many affine functions, and the inequality then extends by monotone convergence to every proper lower semicontinuous convex $\varphi:\R^n\to(-\infty,\infty]$. If $W=\E[X\mid\mathcal G]$ then $\Law(W)\cx\Law(X)$ by Jensen's inequality.

Our first main result is an entropic Gaussian correlation inequality, stated in terms of a common convex minorant.
\begin{theorem}\label{thm:main}
Let $\Sigma_0,\Sigma_1,\dots,\Sigma_m$ be symmetric positive definite $n\times n$ matrices with $\Sigma_0\preceq\Sigma_i$ for $i=1,\dots,m$, and let $\mu_1,\dots,\mu_m$ be centered probability measures on $\R^n$. There is a probability measure $\omega$ on $\R^n$ such that
\[
\omega\cx\mu_i\quad(i=1,\dots,m)\qquad\text{and}\qquad D(\omega\|\gamma_{\Sigma_0})\le\sum_{i=1}^mD(\mu_i\|\gamma_{\Sigma_i}).
\]
\end{theorem}
When $\Sigma_0=\dots=\Sigma_m=\Id$, the conclusion reads $D(\omega\|\gamma)\le\sum_iD(\mu_i\|\gamma)$. The ordering hypothesis, equivalently $\Sigma_0^{-1}\succeq\Sigma_i^{-1}$, cannot be dropped. Indeed, for $\mu_i=\gamma_{\Sigma_i}$ the right-hand side vanishes, which forces $\omega=\gamma_{\Sigma_0}$. Testing $\gamma_{\Sigma_0}\cx\gamma_{\Sigma_i}$ with $\varphi(x)=\langle u,x\rangle^2$ then gives $\langle u,\Sigma_0u\rangle\le\langle u,\Sigma_iu\rangle$ for every $u$. %(Under the hypothesis, the construction in Section~4 produces exactly $\omega=\gamma_{\Sigma_0}$ in this case.)

As a demonstration, we obtain a  tilted Gaussian correlation inequality (GCI).
\begin{corollary}[Tilted GCI]\label{cor:tilted}
Let $\Sigma_0,\dots,\Sigma_m$ be as in Theorem~\ref{thm:main}. Let $g_1,\dots,g_m:\R^n\to[0,\infty)$ be upper semicontinuous and log-concave with $0<\int g_i\,d\gamma_{\Sigma_i}<\infty$ and $\int x\,g_i(x)\,d\gamma_{\Sigma_i}(x)=0$. Then
\begin{align}
\prod_{i=1}^m\int g_i(x)\,d\gamma_{\Sigma_i}(x)\;\le\;\inf_{c\in\R^n}\int\prod_{i=1}^mg_i(x)\,e^{\langle c,x\rangle}\,d\gamma_{\Sigma_0}(x) .\label{eq:GCI}
\end{align}
In particular, if $K_1,\dots,K_m\subset\R^n$ are closed convex sets with $\gamma_{\Sigma_i}(K_i)>0$ and $\int_{K_i}x\,d\gamma_{\Sigma_i}(x)=0$, then $\prod_i\gamma_{\Sigma_i}(K_i)\le\inf_ce^{\langle c,\Sigma_0c\rangle/2}\gamma_{\Sigma_0}\big(\bigcap_iK_i-\Sigma_0c\big)$.
\end{corollary}

Taking $c=0$ recovers Nakamura and Tsuji's Gaussian correlation inequality for  convex sets \cite{NT} with barycenter zero, including its version there with covariances $\Sigma_0^{-1}\succeq\Sigma_i^{-1}$, as well as its extension to centered log-concave functions. For even $g_i$ the infimum is attained at $c=0$. When moreover $\Sigma_0=\dots=\Sigma_m$, the corollary contains the Gaussian correlation inequality of Royen \cite{Royen}. For general (non-even) $g_i$, the tilt strictly decreases the right-hand side whenever  $\prod_ig_i\,\gamma_{\Sigma_0}$ is not centered.  It is interesting to note that no convexity assumptions are imposed on the measures $(\mu_i)$ in Theorem \ref{thm:main}, and   convexity enters the picture entirely through minoration in  the convex order.

\begin{proof}[Proof of Corollary~\ref{cor:tilted}]
Let $\mu_i:=g_i\gamma_{\Sigma_i}/\int g_i\,d\gamma_{\Sigma_i}$, and let $\omega$ be given by Theorem~\ref{thm:main}. Each $\mu_i$ is a log-concave probability measure with a density with respect to Lebesgue measure. That density is therefore bounded, and $\mu_i$ has finite second moments. So $D(\mu_i\|\gamma_{\Sigma_i})<\infty$, and hence $D(\omega\|\gamma_{\Sigma_0})<\infty$. Since $\omega\cx\mu_i$, $\omega$ is centered, and since $-\log g_i$ is proper, convex and lower semicontinuous, $\int\log g_i\,d\omega\ge\int\log g_i\,d\mu_i=D(\mu_i\|\gamma_{\Sigma_i})+\log\int g_i\,d\gamma_{\Sigma_i}$. By the Gibbs variational principle,
\begin{align*}
\log\int\prod_ig_i\,e^{\langle c,x\rangle}d\gamma_{\Sigma_0}
&\ge\int\Big(\sum_i\log g_i+\langle c,x\rangle\Big)d\omega-D(\omega\|\gamma_{\Sigma_0})\\
&\ge\sum_i\log\int g_i\,d\gamma_{\Sigma_i}+\sum_iD(\mu_i\|\gamma_{\Sigma_i})-D(\omega\|\gamma_{\Sigma_0}),
\end{align*}
and the last expression is at least $\sum_i\log\int g_i\,d\gamma_{\Sigma_i}$ because $D(\omega\|\gamma_{\Sigma_0})\le\sum_iD(\mu_i\|\gamma_{\Sigma_i})$. The set version follows with $g_i=1_{K_i}$ and $\int_Ae^{\langle c,x\rangle}d\gamma_{\Sigma_0}=e^{\langle c,\Sigma_0c\rangle/2}\gamma_{\Sigma_0}(A-\Sigma_0c)$.
\end{proof}

For a symmetric positive definite $\Sigma$ and probability measures $\nu,\mu$ on
$\R^n$ with finite second moments, let $W_{2,\Sigma}(\nu,\mu)$ denote the
quadratic Wasserstein distance for the norm $|x|_\Sigma := |\Sigma^{-1/2}x|$, that is,
\[
W_{2,\Sigma}^2(\nu,\mu) = \inf_{\pi}\int|\Sigma^{-1/2}(x-y)|^2\,d\pi(x,y),
\]
the infimum running over couplings $\pi$ of $\nu$ and $\mu$, and write
$W_2 := W_{2,\Id}$.  A Wasserstein analogue of Theorem \ref{thm:main} holds, and is as follows.

\begin{theorem}\label{thm:W2}
Let $\Sigma_0,\Sigma_1,\dots,\Sigma_m$ be symmetric positive definite $n\times n$
matrices with $\Sigma_0\preceq\Sigma_i$ for $i=1,\dots,m$, and let
$\mu_1,\dots,\mu_m$ be centered probability measures on $\R^n$ with finite second
moments. There is a probability measure $\omega$ on $\R^n$ such that
\[
\omega\cx\mu_i\quad(i=1,\dots,m)\qquad\text{and}\qquad
W_{2,\Sigma_0}^2(\omega,\gamma_{\Sigma_0})\le\sum_{i=1}^m W_{2,\Sigma_i}^2(\mu_i,\gamma_{\Sigma_i}).
\]
\end{theorem}

When $\Sigma_0=\dots=\Sigma_m=\Id$, the conclusion reads
$W_2^2(\omega,\gamma)\le\sum_iW_2^2(\mu_i,\gamma)$. As for Theorem~\ref{thm:main}, the ordering
hypothesis cannot be dropped: for $\mu_i=\gamma_{\Sigma_i}$ the right-hand side
vanishes, which forces $\omega=\gamma_{\Sigma_0}$, and $\gamma_{\Sigma_0}\cx\gamma_{\Sigma_i}$
gives $\Sigma_0\preceq\Sigma_i$.

In analogy to Theorem \ref{thm:main} and Corollary \ref{cor:tilted}, 
Theorem~\ref{thm:W2} readily implies a `geometric' Gaussian correlation inequality which bounds expected squared distances to convex sets.
For a nonempty closed convex set $K\subset\R^n$, write $P_K$ for the  projection
onto $K$ in the Euclidean metric, and $d(\cdot,K)$ for the distance to $K$.

\begin{corollary}\label{cor:distance}
Let $K_1,\dots,K_m\subset\R^n$ be nonempty closed convex sets with
$\E P_{K_i}(Z)=0$ for $Z\sim\gamma$ (e.g.\ symmetric sets). Then
$\bigcap_iK_i\neq\emptyset$ and
\begin{align}
\E\,d\Big(Z,\cap_{i=1}^mK_i\Big)^2\le\sum_{i=1}^m\E\,d(Z,K_i)^2.\label{eq:GaussCodim}
\end{align}
\end{corollary}

\begin{proof}
Let $\mu_i:=(P_{K_i})_\#\gamma$, which is centered with finite second moments. Since
$P_{K_i}=\nabla\big(\frac12|x|^2-\frac12d(x,K_i)^2\big)$ is the gradient of a convex
function, it is the Brenier map, and $W_2^2(\mu_i,\gamma)=\E\,d(Z,K_i)^2$. Let
$\omega$ be given by Theorem~\ref{thm:W2} with $\Sigma_0=\dots=\Sigma_m=\Id$. Testing
$\omega\cx\mu_i$ with the convex function $d(\cdot,K_i)$ gives
$\int d(x,K_i)\,d\omega\le\int d(x,K_i)\,d\mu_i=0$, so $\omega$ is supported in
$\bigcap_iK_i$. Hence $\E\,d(Z,\bigcap_iK_i)^2\le W_2^2(\omega,\gamma)\le\sum_i\E\,d(Z,K_i)^2$.
\end{proof}

The expectation in the inequality is necessary, since it can be false pointwise: for two lines through the origin at a small angle
and $z$ far out along their bisector, $d(z,K_1)^2+d(z,K_2)^2$ is much smaller than
$d(z,K_1\cap K_2)^2=|z|^2$. The  hypothesis $\E P_{K_i}(Z)=0$ 
cannot be dropped either: if $K_1,K_2\subset\R^2$ are half-planes through the origin
meeting in a wedge of angle $\theta< \pi/2$, then $\E\,d(Z,K_i)^2=\frac12$ while
$\E\,d(Z,K_1\cap K_2)^2=\frac32-\frac\theta\pi$.

%So, inequality \eqref{eq:GaussCodim} may be interpreted as subadditivity of \emph{Gaussian codimension} of convex sets.

\section{Gaussian Codimension and Applications}\label{sec:GaussCodimension}
While inequality \eqref{eq:GCI} is effectively Nakamura and Tsuji's Gaussian correlation inequality for centered convex sets \cite{NT} (see Section \ref{sec:Remarks}), the geometric inequality \eqref{eq:GaussCodim} appears  new, and generalizes the classical inequality on subadditivity of codimension.  In particular, if $V_1, \dots, V_m\subset \R^n $ are  linear  subspaces, then taking $K_i = V_i$ in \eqref{eq:GaussCodim} recovers 
$$
\operatorname{codim}(V_1 \cap \cdots \cap V_m ) \leq \sum_{i=1}^m \operatorname{codim}( V_i) .
$$
Motivated by this, for a nonempty closed convex set $K\subset \R^n$, define the \emph{Gaussian codimension} of $K$ to be
$$
\operatorname{cd}(K) := \E d(Z,K)^2, ~~~ Z\sim \gamma.
$$
Gaussian codimension $\operatorname{cd}(K)$ is finite, since $d(z,K)\le |z|+d(0,K)$. If $K$ is a linear subspace then $d(z,K)$ is the length of the projection of $z$ onto $K^\perp$, so $\operatorname{cd}(K)=\operatorname{codim}(K)$. If $K$ is a closed convex cone, then by Moreau's decomposition $d(z,K)=|P_{K^\circ}z|$, so $\operatorname{cd}(K)$ is the statistical dimension of the polar cone $K^\circ$, the parameter that governs phase transitions in convex optimization with random data \cite{ALMT14}. In this language, Corollary~\ref{cor:distance} says that Gaussian codimension is  {subadditive} under intersections of suitably centered sets, exactly as codimension is subadditive under intersections of subspaces, with equality for subspaces in general position. For cones, the corresponding additivity of statistical dimension holds only approximately, and only after the cones are placed in random relative position \cite{ALMT14}. Corollary~\ref{cor:distance}  is a deterministic statement, and its price is the centering hypothesis $\E P_{K_i}(Z)=0$, which cannot be dropped by the example following Corollary~\ref{cor:distance}.

Much of high-dimensional convex geometry and discrepancy theory runs on a multiplicative calculus for Gaussian {measure}: the inequalities of \v{S}id\'ak and Khatri and, more generally, the Gaussian correlation inequality bound $\gamma(\bigcap_i K_i)$ below by $\prod_i\gamma(K_i)$; Anderson's inequality controls sections and contractive linear images; and scaling arguments control expanding linear images. In this section we show that Corollary~\ref{cor:distance} supports an \emph{additive} calculus for Gaussian codimension with the same scope (Proposition~\ref{prop:calculus}). Bounded Gaussian codimension is a weaker hypothesis than positive Gaussian measure, since a lower bound on Gaussian measure always yields an upper bound on Gaussian codimension (Lemma~\ref{lem:measure-cd}), but not conversely: subspaces, thin slabs and thin cylinders have Gaussian measure zero or nearly zero, but Gaussian codimension at most their (effective) codimension. As an application, we show that Rothvoss's algorithm for constructive discrepancy minimization in convex sets \cite{Rot17} succeeds under a Gaussian codimension hypothesis instead of a Gaussian measure hypothesis (Theorem~\ref{thm:partial} and Corollary \ref{cor:rothvoss}). %, and deduce a corresponding constructive form of the vector balancing theorem of Gluskin \cite{Glu89} and Giannopoulos \cite{Gia97} (Corollary~\ref{cor:balancing}).

\paragraph{Notation.} Throughout this section, $\xi \sim N(0,1)$ denotes a standard normal random variable, and $\varphi$, $\Phi$ and $\bar\Phi=1-\Phi$ denote its density, distribution function and tail. For a linear subspace $U\subseteq\mathbb{R}^n$, $\operatorname{cd}_U$ is the Gaussian codimension computed in $U$, that is, with $Z$ replaced by a standard Gaussian vector of $U$. When the ambient dimension needs emphasis we write $\operatorname{cd}_m$ for Gaussian codimension in $\mathbb{R}^m$. For a linear map $A:\mathbb{R}^m\to\mathbb{R}^n$, $\sigma_1(A)\ge\sigma_2(A)\ge\cdots$ are its singular values, and $A^{-1}K=\{x\in\mathbb{R}^m:Ax\in K\}$. For a unit vector $u$ and $w\ge 0$, $S(u,w):=\{x:|\langle u,x\rangle|\le w\}$ is the slab of half-width $w$ with normal $u$. Finally, define
\[
  h(s):=\mathbb{E}\,(|\xi|-s)_+^2=2\big[(1+s^2)\bar\Phi(s)-s\varphi(s)\big],\qquad s\ge 0.
\]
The closed form follows from $\int_s^\infty(x-s)^2\varphi(x)\,dx=(1+s^2)\bar\Phi(s)-s\varphi(s)$. The function $h$ decreases from $h(0)=1$, with $h(1)=0.1506\ldots$ and $h(s)\sim 4\varphi(s)/s^3$ as $s\to\infty$.

\paragraph{Examples.}  If $V$ is a linear subspace then $\operatorname{cd}(V)=\operatorname{codim}(V)$. For a slab, $\operatorname{cd}(S(u,w))=h(w)\le 1$. If $P$ is an orthogonal projection of rank $k$ and $r\ge0$, then cylinder $C=\{x:|Px|\le r\}$ satisfies $\operatorname{cd}(C)\le k$.

%We've already seen the subspace identity at the start of this section.  For a slab, $d(z,S(u,w))=(|\langle u,z\rangle|-w)_+$ and $\langle u,Z\rangle\sim g$. For the cylinder, $d(z,C)=(|Pz|-r)_+\le|Pz|$, and $\mathbb{E}|PZ|^2=k$.

\subsection{The Gaussian codimension calculus}

We call a closed convex set $K\subset \R^n$ \emph{projection-centered} if $\mathbb{E}P_{K}(Z)=0$.

\begin{proposition}\label{prop:calculus}
Let $K,K_1,\dots,K_m\subseteq\mathbb{R}^n$ be nonempty closed convex sets.
\begin{enumerate}
  \item[(a)] \emph{Elementary properties.} If $K\subseteq K'$ then $\operatorname{cd}(K')\le\operatorname{cd}(K)$. For orthogonal $O$, $\operatorname{cd}(OK)=\operatorname{cd}(K)$, and $\operatorname{cd}_{n+k}(K\times\mathbb{R}^k)=\operatorname{cd}(K)$.
 % \item[(b)] \emph{Examples.} xxx
  \item[(b)] \emph{Intersections.} If each $K_i$ is projection-centered, then $\operatorname{cd}(\bigcap_iK_i)\le\sum_i\operatorname{cd}(K_i)$.
  \item[(c)] \emph{Sections.} If $K$ is projection-centered and $U$ is a linear subspace, then $\operatorname{cd}_U(K\cap U)\le\operatorname{cd}(K)$.
  \item[(d)] \emph{Linear preimages.} Let $A:\mathbb{R}^m\to\mathbb{R}^n$ be linear. If $K$ is projection-centered and $\|A\|_{\rm op}\le1$, then $\operatorname{cd}_m(A^{-1}K)\le\operatorname{cd}(K)$. If $K$ is symmetric, then for every $A$,
  \[
    \operatorname{cd}_m(A^{-1}K)\le\operatorname{cd}(K)+\#\{i:\sigma_i(A)>1\}\le\operatorname{cd}(K)+\|A\|^2.
  \]
\end{enumerate}
\end{proposition}

\begin{proof}
(a) If $K\subseteq K'$ then $d(\cdot,K')\le d(\cdot,K)$. The second claim holds because $OZ\sim\gamma$, and the third because $d((x,y),K\times\mathbb{R}^k)=d(x,K)$.

%(b) For a subspace, $\mathbb{E}\,d(Z,V)^2=\mathbb{E}|P_{V^\perp}Z|^2=\operatorname{codim}V$. For a slab, $d(z,S(u,w))=(|\langle u,z\rangle|-w)_+$ and $\langle u,Z\rangle\sim g$. For the cylinder, $d(z,C)=(|Pz|-r)_+\le|Pz|$, and $\mathbb{E}|PZ|^2=k$.

(b) This is Corollary~\ref{cor:distance}. Note that $\bigcap_iK_i\neq\emptyset$ by that corollary.

(c) Since $K$ is projection-centered, $0=\mathbb{E}P_K(Z)\in K$, so $K\cap U\ne\emptyset$. Since $K\cap U\subseteq U$, Pythagoras gives $d(z,K\cap U)^2=|P_{U^\perp}z|^2+d(P_Uz,K\cap U)^2$. As $P_UZ$ is a standard Gaussian vector of $U$, taking expectations gives $\operatorname{cd}(K\cap U)=\operatorname{codim}(U)+\operatorname{cd}_U(K\cap U)$. Subspaces are symmetric, hence projection-centered, so by   (b), $\operatorname{cd}(K\cap U)\le\operatorname{cd}(K)+\operatorname{cd}(U) = \operatorname{cd}(K)+\operatorname{codim}(U)$.

(d) Suppose first that $\|A\|_{\rm op}\le1$, and let $B:=(\mathrm{Id}_m-A^*A)^{1/2}$. The map $J(x)=(Ax,Bx)$ is a linear isometry from $\mathbb{R}^m$ onto a subspace $U\subseteq\mathbb{R}^{n+m}$. It carries the standard Gaussian of $\mathbb{R}^m$ to that of $U$, and $J(A^{-1}K)=(K\times\mathbb{R}^m)\cap U$, because $Ax\in K$ if and only if $Jx\in K\times\mathbb{R}^m$. The cylinder $K\times\mathbb{R}^m$ is projection-centered, as $P_{K\times\mathbb{R}^m}(x,y)=(P_Kx,y)$. So by (c) and (a),
\[
  \operatorname{cd}_m(A^{-1}K)=\operatorname{cd}_U\big((K\times\mathbb{R}^m)\cap U\big)\le\operatorname{cd}_{n+m}(K\times\mathbb{R}^m)=\operatorname{cd}(K).
\]
For general $A$ and symmetric $K$, write a singular value decomposition $A=U_0\Sigma V_0^*$ with $U_0,V_0$ orthogonal and $\Sigma$ an $n\times m$ diagonal matrix. Let $T$ be the $n\times n$ diagonal matrix with entries $\max\{\Sigma_{ii},1\}$ (and $1$ beyond the rank of $A$), and let $C:=T^{-1}\Sigma$, so that $\|C\|_{\rm op}\le1$ and $A=U_0TCV_0^*$. Let $E$ be the subspace of $\mathbb{R}^n$ on which the coordinates $i$ with $\Sigma_{ii}>1$ vanish; its codimension is $k:=\#\{i:\sigma_i(A)>1\}$. Since $T$ acts as the identity on $E$, the symmetric set $L:=U_0^*K\cap E$ satisfies $L\subseteq T^{-1}U_0^*K$. Hence $A^{-1}K=V_0C^{-1}(T^{-1}U_0^*K)\supseteq V_0C^{-1}L$, and by (a), the contractive case, and (b),
\[
  \operatorname{cd}_m(A^{-1}K)\le\operatorname{cd}_m(C^{-1}L)\le\operatorname{cd}(L)\le\operatorname{cd}(U_0^*K)+\operatorname{cd}(E)=\operatorname{cd}(K)+k.
\]
Finally, $k\le\sum_i\sigma_i(A)^2=\|A\|^2$.
\end{proof}

The important point is that each part of Proposition~\ref{prop:calculus} has a classical counterpart for Gaussian measure, with products in place of sums: (b) corresponds to $\gamma(\bigcap_iK_i)\ge\prod_i\gamma(K_i)$, which is the Gaussian correlation inequality \cite{NT, Royen}, and the inequality of \v{S}id\'ak \cite{Sid67} and Khatri \cite{Kha67} when all but one of the sets are slabs; (c) and the contractive case of (d) correspond to the consequences $\gamma_U(K\cap U)\ge\gamma(K)$ and $\gamma_m(A^{-1}K)\ge\gamma(K)$ of Anderson's inequality \cite{And55} for symmetric $K$; and the general case of (d) corresponds to Rothvoss's bound $\gamma_m(A^{-1}K)\ge\gamma(K)\,e^{-\|A\|^2}$ \cite{Rot17}, under the identification $\operatorname{cd}\leftrightarrow\log(1/\gamma)$. The next lemma makes this identification precise in one direction.

\begin{lemma}\label{lem:measure-cd}
For every nonempty closed convex $K\subseteq\mathbb{R}^n$ with $\gamma(K)>0$,
\[
  \operatorname{cd}(K)\le 2\log\frac{1}{\gamma(K)}.
\]
\end{lemma}
\begin{proof}
This is Marton's argument \cite{Mar86}. 
Let $\gamma|_K:=\gamma(\cdot\cap K)/\gamma(K)$. Any coupling $(Z,Y)$ of $\gamma$ and $\gamma|_K$ has $Y\in K$ almost surely, so $d(Z,K)\le|Z-Y|$. Minimizing over couplings and applying Talagrand's transportation inequality \cite{Tal96},
$$\operatorname{cd}(K)\le W_2^2(\gamma,\gamma|_K)\le2D(\gamma|_K\|\gamma)=2\log\frac1{\gamma(K)}.$$
%For the cylinder, $\gamma(C)=\mathbb{P}(\chi^2_k\le r^2)\le(er^2/k)^{k/2}$ by the Chernoff bound $\mathbb{P}(\chi_k^2\le xk)\le(xe^{1-x})^{k/2}$, $x\le1$.
\end{proof}

Conversely, we note that $\operatorname{cd}(K)$ does not control $\gamma(K)$: for a subspace $V$ of codimension $k\ge1$, $\operatorname{cd}(V)=k$ while $\gamma(V)=0$; for the cylinder  $C=\{x:|Px|\le r\}$ with $P$  an orthogonal projection of rank $k$ and $r^2\le k$, $\operatorname{cd}(C)\le k$ while $\log\frac1{\gamma(C)}\ge\frac k2\log\frac{k}{e r^2}$, which is unbounded as $r\to0$; and $\operatorname{cd}(S(u,w))\le1$ while $\gamma(S(u,w))=2\Phi(w)-1\to0$ as $w\to0$.

\begin{remark}\label{rem:two-functionals}
Both sides of Lemma~\ref{lem:measure-cd} are extremal problems over the probability measures carried by $K$:
\[
  \operatorname{cd}(K)=\min_{\nu(K)=1}W_2^2(\gamma,\nu),\qquad \log\frac{1}{\gamma(K)}=\min_{\nu(K)=1}D(\nu\|\gamma).
\]
For closed convex $K$, the first minimum is attained at $(P_K)_\#\gamma$, since $P_K=\nabla(\frac12|x|^2-\frac12d(x,K)^2)$ is the gradient of a convex function and hence the Brenier map, as in the proof of Corollary~\ref{cor:distance}. The second is attained at $\gamma|_K$ by the Gibbs variational principle. In this sense the measure calculus and the codimension calculus are the entropic and quadratic-transport versions of a single problem. Their subadditivity statements, the Gaussian correlation inequality for centered convex sets and Corollary~\ref{cor:distance}, are the set versions of Theorems~\ref{thm:main} and~\ref{thm:W2}, respectively, and Lemma~\ref{lem:measure-cd} is Talagrand's inequality comparing the two. Gaussian isoperimetry \cite{Bor75,ST74} gives the sharp bound $\operatorname{cd}(K)\le\mathbb{E}(\xi+s_0)_+^2$ with $s_0=-\Phi^{-1}(\gamma(K))$, attained by half-spaces, which improves on Lemma~\ref{lem:measure-cd} only by lower-order terms as $\gamma(K)\to 0$.
\end{remark}

\subsection{Application to partial colorings}

Let $Q_n:=[-1,1]^n$. A point $y\in Q_n$ is a \emph{partial coloring}, and its colored coordinates are those with $y_i\in\{\pm1\}$. Rothvoss \cite{Rot17} showed that if $K\subseteq\mathbb{R}^n$ is symmetric and convex with $\gamma(K)\ge e^{-n/500}$, then for $Z\sim\gamma$ the point
\begin{equation}\label{eq:rothvoss}
  y^*:=P_{K\cap Q_n}(Z)
\end{equation}
has at least $n/9000$ colored coordinates with probability $1-e^{-\Omega(n)}$, and he deduced constructive proofs of the theorems of Spencer \cite{Spe85} and of  Gluskin \cite{Glu89} and Giannopoulos \cite{Gia97}. Given a separation oracle for $K$,  computing $y^*$ is a standard convex optimization problem.  We show that the same algorithm succeeds under a weaker Gaussian codimension hypothesis. For $\varepsilon\in(0,\frac12]$, write $\mathrm{H}(\varepsilon):=-\varepsilon\log\varepsilon-(1-\varepsilon)\log(1-\varepsilon)$ for the entropy in nats, so that the number of subsets of $[n]$ of size at most $\varepsilon n$ is at most $e^{\mathrm{H}(\varepsilon)n}$.

\begin{theorem}\label{thm:partial}
Let $K\subseteq\mathbb{R}^n$ be a nonempty closed convex set with $\mathbb{E}P_K(Z)=0$ (e.g.\ symmetric) and $\operatorname{cd}(K)\le\kappa n$. Let $\varepsilon\in(0,\frac12]$ satisfy
\begin{equation}\label{eq:budget}
  \sqrt{\kappa+h(1)\,\varepsilon}+\sqrt{2\mathrm{H}(\varepsilon)}<\sqrt{h(1)}.
\end{equation}
Then there are $c,n_0>0$ depending only on $\kappa$ and $\varepsilon$ such that for $n\ge n_0$, with probability at least $1-2e^{-cn}$, the point $y^*$ in \eqref{eq:rothvoss} has more than $\varepsilon n$ colored coordinates.
\end{theorem}
We note that every $\kappa<h(1)$ admits some $\varepsilon>0$ satisfying \eqref{eq:budget} by continuity.%; for instance, $\varepsilon=10^{-3}$ is admissible for $\kappa\le0.068$, and $\varepsilon=1/9000$ for $\kappa\le0.116$.
\begin{proof}
For $I\subseteq[n]$ let $K(I):=K\cap\bigcap_{i\in I}S(e_i,1)$ be $K$ with only the cube constraints indexed by $I$ imposed, and let $I^*:=\{i:|y^*_i|=1\}$. Fix $\eta,s>0$ so small that
\begin{equation}\label{eq:nonasymp}
  \sqrt{\kappa+h(1)\varepsilon}+\sqrt{2(\mathrm{H}(\varepsilon)+\eta)}+s<\sqrt{h(1)-1/n}
\end{equation}
for all $n\ge n_0$, which is possible by \eqref{eq:budget}.

\emph{Step 1: closeness to every $K(I)$.} The slabs $S(e_i,1)$ are symmetric with $\operatorname{cd}(S(e_i,1))=h(1)$, so by Proposition~\ref{prop:calculus}(b), $\operatorname{cd}(K(I))\le(\kappa+h(1)\varepsilon)n$ whenever $|I|\le\varepsilon n$. The function $d(\cdot,K(I))$ is $1$-Lipschitz, and $\mathbb{E}\,d(Z,K(I))\le\operatorname{cd}(K(I))^{1/2}$, so by Gaussian concentration \cite{Led01},
\[
  \mathbb{P}\Big(d(Z,K(I))\ge\sqrt{(\kappa+h(1)\varepsilon)n}+\sqrt{2(\mathrm{H}(\varepsilon)+\eta)n}\Big)\le e^{-(\mathrm{H}(\varepsilon)+\eta)n}.
\]
By a union bound over the at most $e^{\mathrm{H}(\varepsilon)n}$ sets $I$ with $|I|\le\varepsilon n$, with probability at least $1-e^{-\eta n}$ the displayed event fails for all such $I$ simultaneously.

\emph{Step 2: distance from the cube.} We have $d(z,Q_n)^2=\sum_i(|z_i|-1)_+^2$, so $\mathbb{E}\,d(Z,Q_n)^2=h(1)n$. By the Gaussian Poincar\'e inequality $\operatorname{Var}d(Z,Q_n)\le1$, so $\mathbb{E}\,d(Z,Q_n)\ge\sqrt{h(1)n-1}$, and by Gaussian concentration, $d(Z,Q_n)>\sqrt{h(1)n-1}-s\sqrt n$ with probability at least $1-e^{-s^2n/2}$.

\emph{Step 3: localization.} We claim $y^*=P_{K(I^*)}(Z)$. Indeed $y^*\in K\cap Q_n\subseteq K(I^*)$. If some $x\in K(I^*)$ had $|Z-x|<|Z-y^*|$, then $y_\tau:=y^*+\tau(x-y^*)\in K(I^*)$ for $\tau\in(0,1]$. Since $|y^*_i|<1$ for the finitely many $i\notin I^*$, also $y_\tau\in Q_n$ for small $\tau>0$, and 
$$|Z-y_\tau|\le(1-\tau)|Z-y^*|+\tau|Z-x|<|Z-y^*|,$$ contradicting the definition of $y^*$. Hence $d(Z,K\cap Q_n)=d(Z,K(I^*))$.

\emph{Conclusion.} On the intersection of the events of Steps 1 and 2, suppose $|I^*|\le\varepsilon n$. Since $K\cap Q_n\subseteq Q_n$, Step 3 gives
\[
  \sqrt{h(1)n-1}-s\sqrt n<d(Z,Q_n)\le d(Z,K\cap Q_n)=d(Z,K(I^*))<\sqrt{(\kappa+h(1)\varepsilon)n}+\sqrt{2(\mathrm{H}(\varepsilon)+\eta)n},
\]
contradicting \eqref{eq:nonasymp}. So $|I^*|>\varepsilon n$ with probability at least $1-e^{-\eta n}-e^{-s^2n/2}$.
\end{proof}

In the form closest to Rothvoss's statement, Theorem~\ref{thm:partial} reads as follows.

\begin{corollary}\label{cor:rothvoss}
Let $K\subseteq\mathbb{R}^n$ be a nonempty closed convex set with $\mathbb{E}P_K(Z)=0$ (e.g.\ symmetric) and
\[
  \operatorname{cd}(K)\le\frac{n}{9},
\]
which holds in particular if $\gamma(K)\ge e^{-n/18}$. Then with probability $1-e^{-\Omega(n)}$, the point $y^*$ in \eqref{eq:rothvoss} has at least $n/9000$ colored coordinates.
\end{corollary}

\begin{proof}
With $\kappa=1/9$ and $\varepsilon=1/9000$, the left side of \eqref{eq:budget} is $0.3807\ldots$, while $\sqrt{h(1)}=0.3881\ldots$, so Theorem~\ref{thm:partial} applies. The second claim follows from Lemma~\ref{lem:measure-cd}.
\end{proof}

Corollary~\ref{cor:rothvoss} has the same algorithm and the same conclusion as Rothvoss's theorem, and its hypothesis is weaker than his, since $\gamma(K)\ge e^{-n/500}$ gives $\operatorname{cd}(K)\le n/250$ by Lemma~\ref{lem:measure-cd}. The improvement in the measure exponent, from $1/500$ to $1/18$, is not the main point, since the constants in \cite{Rot17} were not optimized. The main point is that the hypothesis of Corollary~\ref{cor:rothvoss} is valid for thin bodies, and in particular for certain bodies of Gaussian measure zero, to which Rothvoss's measure hypothesis does not apply. By Proposition~\ref{prop:calculus}, the budget $\operatorname{cd}(K)\le n/9$ may be spent on any projection-centered constraints, at a cost of $\operatorname{codim}V$ for a subspace $V$, at most $1$ for a slab of any width, and at most $k$ for a rank-$k$ cylinder of any radius, while their costs $\log(1/\gamma)$ are infinite or unbounded. For polytopes, constraint costs that stay bounded as the slabs become thin are a feature of the partial coloring method of Lovett and Meka \cite{LM15}, which also colors a much larger fraction of coordinates. Corollary~\ref{cor:rothvoss} extends bounded per-constraint costs to general convex bodies, such as intersections of slabs with thin cylinders, which are neither polytopes nor of large Gaussian measure.

More broadly, we expect that some arguments in convex geometry  that use Gaussian measure only through the classical counterparts of Proposition 5 (the Gaussian correlation inequality, Anderson's inequality, and scaling bounds) can be executed with Gaussian codimension instead. By Lemma 6 this can only weaken the hypotheses, and, as for Rothvoss's algorithm, the resulting statements extend to thin sets.

\section{Stochastic Tools}\label{sec:StochTools}
To prepare for the proof of Theorem \ref{thm:main}, we recall a few facts about   martingale representations, found  in \cite{EM} and related to   Lehec's representation of entropy in terms of F\"ollmer's drift \cite{Follmer, Lehec}. 
Let $\mu$ be a centered probability measure on $\R^n$ with compact support and $D(\mu\|\gamma)<\infty$, and let $f=d\mu/d\gamma$. With $P_sf(x)=\E f(x+\sqrt s\,Z)$ the heat semigroup, set, for $t\in[0,1)$,
\[
v(t,x):=\nabla\log P_{1-t}f(x),\qquad \Gamma(t,x):=\Id+(1-t)\nabla^2\log P_{1-t}f(x).
\]
By \cite[Prop.~1]{EM}, $\Gamma(t,x)=\mathrm{Cov}(\mu_{t,x})/(1-t)$, where $\mu_{t,x}(dy)\propto e^{\langle x,y\rangle/(1-t)-t|y|^2/2(1-t)}\mu(dy)$ is equivalent to $\mu$, hence absolutely continuous. So $\Gamma$ is continuous and positive definite. If $\operatorname{supp}\mu\subset\{|y|\le R\}$, then $\Gamma\preceq R^2(1-t)^{-1}\Id$, so $\nabla v=(\Gamma-\Id)/(1-t)$ is bounded on $[0,1-\delta]\times\R^n$ for each $\delta>0$. In particular, $dX_t=d\beta_t+v(t,X_t)\,dt$, $X_0=0$, has pathwise unique solutions. So on any filtered space where $\beta$ is a Brownian motion, $(X,\beta)$ has the law of the Föllmer process of $\mu$ and its driving Brownian motion.

\begin{lemma}[{\cite{Follmer,Lehec}, \cite[Sec.~2, eqs.~(10)--(12)]{EM}}]\label{lem:follmer}
Let $\mu$ be as above, let $\beta$ be a Brownian motion with respect to a filtration $(\F_t)$, and let $X$ be an $(\F_t)$-adapted solution of $dX_t=d\beta_t+v(t,X_t)\,dt$, $X_0=0$, on $[0,1)$. Write $\Gamma_t=\Gamma(t,X_t)$. Then $X_1:=\lim_{t\to1}X_t$ exists a.s., $X_1\sim\mu$, and
\[
X_1=\int_0^1\Gamma_t\,d\beta_t,\qquad D(\mu\|\gamma)=\frac12\int_0^1\frac{\E\|\Id-\Gamma_t\|^2}{1-t}\,dt.
\]
\end{lemma}

\begin{lemma}[{\cite[eq.~(9)]{EM}}]\label{lem:girsanov}
Let $B$ be a Brownian motion with respect to a filtration $(\F_t)$, and let $A$ be an $(\F_t)$-predictable process of positive definite matrices with $\int_0^1\E\|\Id-A_t\|^2\frac{dt}{1-t}<\infty$. Then
\[
D\Big(\Law\Big(\int_0^1A_t\,dB_t\Big)\Big\|\gamma\Big)\le\frac12\int_0^1\frac{\E\|\Id-A_t\|^2}{1-t}\,dt .
\]
\end{lemma}
We also need the following elementary identity; it will also be used to prove Theorem \ref{thm:W2}.
\begin{lemma}[Projection onto a common noise]\label{lem:proj}
Let $B$ and $B'$ be independent Brownian motions with respect to a filtration $(\F_t)$, and let $K,K'$ be $(\F_t)$-predictable matrix processes with $\E\int_0^1(\|K_t\|^2+\|K'_t\|^2)dt<\infty$. Let $(\F^B_t)$ be the filtration generated by $B$. Then
\[
\E\Big[\int_0^1K_t\,dB_t+\int_0^1K'_t\,dB'_t\,\Big|\,\F^B_1\Big]=\int_0^1\E[K_t\mid\F^B_t]\,dB_t ,
\]
where $\E[K_t\mid\F^B_t]$ denotes the $(\F^B_t)$-predictable projection.
\end{lemma}
\begin{proof}
Both sides are $\F^B_1$-measurable and square-integrable, the right side by construction, so it
suffices to show that they have the same inner product with every $Z\in L^2(\F^B_1)$, coordinatewise.
Every such $Z$ has the form $Z=\E Z+\int_0^1\zeta_t\cdot dB_t$ with $\zeta$ an $(\F^B_t)$-predictable
$\R^n$-valued process. The stochastic integrals have mean zero, so the constant $\E Z$ contributes
nothing on either side, and $\E[Z\int K'dB']=0$ since $\langle B,B'\rangle=0$. By It\^o's isometry,
and since $\zeta_t$ is $\F^B_t$-measurable,
$$\E\Big[Z\int_0^1K_t\,dB_t\Big]=\E\int_0^1K_t\zeta_t\,dt=\E\int_0^1\E[K_t\mid\F^B_t]\,\zeta_t\,dt
=\E\Big[Z\int_0^1\E[K_t\mid\F^B_t]\,dB_t\Big].$$
\end{proof}

\section{A matrix inequality}

\begin{lemma}\label{lem:matrix}
Let $G_1,\dots,G_m$ be symmetric positive definite $n\times n$ matrices, let $T_1,\dots,T_m$ be $n\times n$ matrices with $T_iT_i^*\succeq\Id$, and write $P_i:=T_iG_i^2T_i^*$. There is a symmetric $A\succ0$ with $A^2\preceq P_i$ for all $i$ and
\[
\|\Id-A\|^2\le\sum_{i=1}^m\|\Id-G_i\|^2 .
\]
The minimizer of $L\mapsto\tr(\Id-L^{1/2})^2$ over $\{0\preceq L\preceq P_i\ \forall i\}$ is unique, positive definite, and depends continuously on $(G_i)$, and $A$ can be taken to be its square root.
\end{lemma}

\begin{proof}
Each $T_i$ is invertible, so each $P_i$ is positive definite. The function $\Phi(L)=\tr(\Id-L^{1/2})^2=n-2\tr L^{1/2}+\tr L$ is strictly convex on positive semidefinite matrices. The feasible set is compact and convex, and it contains a neighborhood of $\varepsilon\Id$ for small $\varepsilon>0$, so it varies continuously with $(P_i)$. Hence the minimizer $L_*$ is unique and continuous in $(G_i)$.
\begin{itemize}
\item $L_*\succ0$: otherwise, moving from $L_*$ towards $\varepsilon\Id$ would decrease $\Phi$, because $L\mapsto\tr L^{1/2}$ has infinite directional derivative there.
\item By Slater's condition, $\Phi(L_*)$ equals the supremum over $Y_1,\dots,Y_m\succeq0$ of the dual function.
\end{itemize}
Writing $Y=\sum_iY_i$ and $S=L^{1/2}$, the dual function is
\[
\inf_{S\succeq0}\Big[\tr\big((\Id+Y)S^2\big)-2\tr S\Big]+n-\sum_i\tr(Y_iP_i)=n-\tr(\Id+Y)^{-1}-\sum_i\tr(Y_iP_i),
\]
the infimum being attained at $S=(\Id+Y)^{-1}$. Let $h(t)=t/(1+t)$, so that $n-\tr(\Id+Z)^{-1}=\tr h(Z)$ for $Z\succeq0$. Since $\tr(Y_iP_i)=\tr(T_i^*Y_iT_iG_i^2)$, the same minimization with $T_i^*Y_iT_i$ in place of $Y$ shows that for each $i$,
\[
\|\Id-G_i\|^2+\tr(Y_iP_i)=\tr\big((\Id+T_i^*Y_iT_i)G_i^2\big)-2\tr G_i+n\ \ge\ \tr h(T_i^*Y_iT_i)\ \ge\ \tr h(Y_i).
\]
For the last inequality, note that $T_i^*Y_iT_i=(Y_i^{1/2}T_i)^*(Y_i^{1/2}T_i)$ has the same eigenvalues as $Y_i^{1/2}T_iT_i^*Y_i^{1/2}\succeq Y_i$. So by Weyl's monotonicity principle its ordered eigenvalues dominate those of $Y_i$, and $h$ is increasing. (This is the only place where $T_iT_i^*\succeq\Id$ is used.) It therefore suffices to show $\tr h(Y)\le\sum_i\tr h(Y_i)$, i.e.\ $n-\tr(\Id+Y)^{-1}\le\sum_i\big(n-\tr(\Id+Y_i)^{-1}\big)$. Since $(\Id+Y)^{-1}\preceq(\Id+Y_i)^{-1}$,
\[
\tr h(Y)=\sum_i\tr\Big(Y_i^{1/2}(\Id+Y)^{-1}Y_i^{1/2}\Big)\le\sum_i\tr\Big(Y_i^{1/2}(\Id+Y_i)^{-1}Y_i^{1/2}\Big)=\sum_i\tr h(Y_i).\qedhere
\]
\end{proof}

\section{Proof of Theorem~\ref{thm:main}}\label{sec:ProofOfEntropicGCI}

If $\Sigma$ is symmetric positive definite, then $x\mapsto\Sigma^{-1/2}x$ pushes $\gamma_\Sigma$ forward to $\gamma$. Relative entropy is invariant under bijections applied to both measures, so
\begin{equation}\label{eq:whiten}
D(\mu\|\gamma_\Sigma)=D\big((\Sigma^{-1/2})_\#\mu\,\big\|\,\gamma\big).
\end{equation}
We may assume $D(\mu_i\|\gamma_{\Sigma_i})<\infty$ for each $i$; otherwise take $\omega=\delta_0$. Set
\[
T_i:=\Sigma_0^{-1/2}\Sigma_i^{1/2},\qquad\text{so that}\qquad T_iT_i^*=\Sigma_0^{-1/2}\Sigma_i\Sigma_0^{-1/2}\succeq\Id\quad\text{and}\quad\Sigma_i^{1/2}T_i^{-1}=\Sigma_0^{1/2},
\]
where the inequality is the hypothesis $\Sigma_0\preceq\Sigma_i$.

\vskip1ex

\noindent {\bf Case of compact supports.} Assume first that each $\mu_i$ has compact support. Let $\nu_i:=(\Sigma_i^{-1/2})_\#\mu_i$, which is centered with compact support and, by \eqref{eq:whiten}, $D(\nu_i\|\gamma)=D(\mu_i\|\gamma_{\Sigma_i})<\infty$. Let $v_i,\Gamma_i$ be the functions associated with $\nu_i$. Consider the system, for $t\in[0,1)$ and $i=1,\dots,m$,
\begin{equation}\label{eq:system}
dX^i_t=C^i_t\,dB_t+\big(\Id-C^i_t(C^i_t)^*\big)^{1/2}dB^i_t+v_i(t,X^i_t)\,dt,\qquad X^i_0=0,
\end{equation}
driven by independent Brownian motions $B,B^1,\dots,B^m$, with  
\[
\Gamma^i_t:=\Gamma_i(t,X^i_t),\qquad A_t:=A(\Gamma^1_t,\dots,\Gamma^m_t),\qquad C^i_t:=(\Gamma^i_t)^{-1}T_i^{-1}A_t ,
\]
where $A(\cdot)$ is the continuous selection of Lemma~\ref{lem:matrix} for the matrices $T_i$ above. Since $A_t^2\preceq T_i(\Gamma^i_t)^2T_i^*$, we have $C^i_t(C^i_t)^*=(\Gamma^i_t)^{-1}T_i^{-1}A_t^2(T_i^{-1})^*(\Gamma^i_t)^{-1}\preceq\Id$, so each $C^i_t$ is a contraction.
\begin{itemize}
\item \emph{Existence.} The coefficients of \eqref{eq:system} are continuous on $[0,1)\times\R^{nm}$. The diffusion coefficient is bounded, and the drift has linear growth on each $[0,1-\delta]$, which rules out explosion before time $1$. By classical weak existence results for SDEs with continuous coefficients (see, e.g., \cite[Ch.~IV]{IW}), \eqref{eq:system} therefore has a weak solution on $[0,1)$. That is, on some filtered probability space, $B,B^1,\dots,B^m$ are $(\F_t)$-Brownian motions and the $X^i$ are adapted.
\item \emph{Each $X^i$ is a Föllmer process.} By Lévy's characterization, the process
\[
B^{(i)}:=\int C^i\,dB+\int(\Id-C^iC^{i*})^{1/2}dB^i
\]
is an $(\F_t)$-Brownian motion, and $dX^i=dB^{(i)}+v_i(t,X^i)\,dt$. By Lemma~\ref{lem:follmer}, $X^i_1\sim\nu_i$, and since $\Gamma^i_tC^i_t=T_i^{-1}A_t$,
\[
X^i_1=\int_0^1\Gamma^i_t\,dB^{(i)}_t=\int_0^1T_i^{-1}A_t\,dB_t+\int_0^1\Gamma^i_t\big(\Id-C^i_tC^{i*}_t\big)^{1/2}dB^i_t .
\]
\end{itemize}
Hence $Z^i:=\Sigma_i^{1/2}X^i_1\sim\mu_i$, and since $\Sigma_i^{1/2}T_i^{-1}=\Sigma_0^{1/2}$,
\[
Z^i=\int_0^1\Sigma_0^{1/2}A_t\,dB_t+\int_0^1\Sigma_i^{1/2}\Gamma^i_t\big(\Id-C^i_tC^{i*}_t\big)^{1/2}dB^i_t .
\]
Since $\Sigma_0^{1/2}A_t=\Sigma_i^{1/2}\Gamma^i_tC^i_t$, both integrands have norm at most $\|\Sigma_i^{1/2}\|_{\mathrm{op}}\|\Gamma^i_t\|$, and $\E\int_0^1\|\Gamma^i_t\|^2dt=\E|X^i_1|^2<\infty$.

Let $\bar A_t:=\E[A_t\mid\F^B_t]\succ0$ and $W:=\Sigma_0^{1/2}\int_0^1\bar A_t\,dB_t$. By Lemma~\ref{lem:proj}, $W=\E[Z^i\mid\F^B_1]$ for every $i$, so $\omega:=\Law(W)\cx\mu_i$. By conditional Jensen and Lemma~\ref{lem:matrix},
\begin{align}
\E\|\Id-\bar A_t\|^2\le\E\|\Id-A_t\|^2\le\sum_{i=1}^m\E\|\Id-\Gamma^i_t\|^2 . \label{eq:NormInequalityStoch}
\end{align}
So by \eqref{eq:whiten} and Lemmas~\ref{lem:girsanov} and~\ref{lem:follmer},
\[
D(\omega\|\gamma_{\Sigma_0})=D\Big(\Law\Big(\int_0^1\bar A_t\,dB_t\Big)\Big\|\gamma\Big)\le\sum_iD(\nu_i\|\gamma)=\sum_iD(\mu_i\|\gamma_{\Sigma_i}).
\]

\vskip1ex

\noindent {\bf General measures.} 
Let $\mu$ be centered with $D(\mu\|\gamma)<\infty$, and write $f=d\mu/d\gamma$. Let $\mu^R$ be the law of $Y-\E Y$, where $Y\sim\mu(\cdot\mid|y|\le R)$. Then $\mu^R$ is centered with compact support, $\mu^R\to\mu$ in $W_1$, and
\begin{align*}
D(\mu^R\|\gamma)&=D\big(\mu(\cdot\mid|y|\le R)\big\|\gamma\big)-\tfrac12|\E Y|^2\\
&\le\frac{1}{\mu(|y|\le R)}\int_{|y|\le R}f\log f\,d\gamma-\log\mu(|y|\le R)\xrightarrow[R\to\infty]{}D(\mu\|\gamma),
\end{align*}
by dominated convergence, since $f\log f\ge-1/e$.

Now let $\mu_1,\dots,\mu_m$ be as in Theorem~\ref{thm:main}, put $\nu_i:=(\Sigma_i^{-1/2})_\#\mu_i$, which is centered with $D(\nu_i\|\gamma)=D(\mu_i\|\gamma_{\Sigma_i})<\infty$ by \eqref{eq:whiten}, and let $\mu_i^R:=(\Sigma_i^{1/2})_\#\nu_i^R$. Then $\mu_i^R$ is centered with compact support, $\mu_i^R\to\mu_i$ in $W_1$, and $\limsup_RD(\mu_i^R\|\gamma_{\Sigma_i})=\limsup_RD(\nu_i^R\|\gamma)\le D(\mu_i\|\gamma_{\Sigma_i})$.
Let $\omega^R$ be given by the compact case for $(\mu_i^R)_i$. Testing $\omega^R\cx\mu^R_1$ with the convex functions $(|x|-K)_+$ shows that $(\omega^R)$ is uniformly integrable, since $(\mu^R_1)$ is. So along a subsequence, $\omega^R\to\omega$ in $W_1$. For Lipschitz convex $\varphi$, $\int\varphi\,d\omega=\lim\int\varphi\,d\omega^R\le\lim\int\varphi\,d\mu_i^R=\int\varphi\,d\mu_i$. By lower semicontinuity of $D(\cdot\|\gamma_{\Sigma_0})$,
\[
D(\omega\|\gamma_{\Sigma_0})\le\liminf_RD(\omega^R\|\gamma_{\Sigma_0})\le\limsup_R\sum_iD(\mu_i^R\|\gamma_{\Sigma_i})\le\sum_iD(\mu_i\|\gamma_{\Sigma_i}).\qquad\qed
\]

\section{The Wasserstein Analogue}
The proof of Theorem \ref{thm:W2} follows almost identically to that of Theorem \ref{thm:main}, except we use a martingale representation induced by Brenier's optimal transport map, instead of the F\"ollmer martingale.   This process is described below.

\subsection*{Martingales generated by Brenier maps}

Let $\nu$ be a centered probability measure on $\R^n$ with finite second moments.
By Brenier's theorem \cite{Brenier} \cite[Thm.~2.12]{Villani}, there is a convex function
$\varphi:\R^n\to\R\cup\{+\infty\}$ with $(\nabla\varphi)_\#\gamma=\nu$, and the
coupling $(Z,\nabla\varphi(Z))$, $Z\sim\gamma$, is optimal, in the sense that
$W_2^2(\nu,\gamma)=\E|\nabla\varphi(Z)-Z|^2$. The domain of $\varphi$ is convex and
has full $\gamma$-measure, so it is dense and its interior is $\R^n$; hence
$\varphi$ is finite and locally Lipschitz on $\R^n$, and $\nabla\varphi\in L^2(\gamma)$.
With $P_s$ the heat semigroup as in Section~\ref{sec:StochTools}, set, for $t\in[0,1)$,
\[
u(t,y) := P_{1-t}\nabla\varphi(y) = \nabla P_{1-t}\varphi(y),\qquad
H(t,y) := \nabla u(t,y) = \nabla^2 P_{1-t}\varphi(y).
\]
Since $\nabla\varphi\in L^2(\gamma)$ and
$\varphi(0)+\langle p,x\rangle\le\varphi(x)\le\varphi(0)+\langle\nabla\varphi(x),x\rangle$
for $p\in\partial\varphi(0)$ and a.e.\ $x$, differentiation under the integral sign shows
that $u$ is smooth on $[0,1)\times\R^n$ and solves $\partial_tu+\frac12\Delta u=0$.
Since $P_{1-t}\varphi$ is an average of translates of $\varphi$, it is convex, so
$H(t,y)$ is symmetric positive semidefinite. If moreover $\varphi-\frac\varepsilon2|x|^2$
is convex, then so is $P_{1-t}\varphi-\frac\varepsilon2|x|^2$ up to an additive
constant, and $H\succeq\varepsilon\Id$.

\begin{lemma}\label{lem:brenier}
Let $\nu,\varphi,H$ be as above, let $Y$ be a Brownian motion with respect to a
filtration $(\mathcal F_t)$, and write $H_t=H(t,Y_t)$. Then
\[
X_1 := \nabla\varphi(Y_1) = \int_0^1H_t\,dY_t\sim\nu,\qquad
W_2^2(\nu,\gamma) = \E|X_1-Y_1|^2 = \int_0^1\E\|\Id-H_t\|^2\,dt.
\]
\end{lemma}

\begin{proof}
Since $Y_1-Y_t$ is independent of $\mathcal F_t$ with law $\gamma_{(1-t)\Id}$,
$M_t:=u(t,Y_t)=\E[\nabla\varphi(Y_1)\mid\mathcal F_t]$, and $M_0=\int x\,d\nu=0$. By
It\^o's formula and $\partial_tu+\frac12\Delta u=0$, $M_t=\int_0^tH_r\,dY_r$ for
$t<1$. By It\^o's isometry, $\int_0^t\E\|H_r\|^2dr=\E|M_t|^2\le\E|\nabla\varphi(Y_1)|^2<\infty$,
so $\int_0^1H_t\,dY_t$ is defined, and by $L^2$ martingale convergence it equals
$\lim_{t\to1}M_t=\nabla\varphi(Y_1)$. Since $Y_1\sim\gamma$, $X_1\sim\nu$ and $(Y_1,X_1)$
is the optimal coupling, so by It\^o's isometry again,
$W_2^2(\nu,\gamma)=\E|\int_0^1(H_t-\Id)\,dY_t|^2=\int_0^1\E\|H_t-\Id\|^2dt$.
\end{proof}

Compared with Lemma~\ref{lem:follmer}, the coupling $(Y_1,X_1)$ is now optimal under $W_2$, which gives an
identity for $W_2^2(\nu,\gamma)$ that can be exploited for inequalities of the form \eqref{eq:NormInequalityStoch}.  The martingale representation $dX_t = H_t dY_t$ in Lemma \ref{lem:brenier} is the Bass martingale starting at $0$. 

\subsection*{Proof of Theorem~\ref{thm:W2}}

Since $x\mapsto\Sigma^{-1/2}x$ pushes $\gamma_\Sigma$ forward to
$\gamma$ and maps couplings to couplings,
\begin{equation}
W_{2,\Sigma}(\mu,\gamma_\Sigma) = W_2\big((\Sigma^{-1/2})_\#\mu,\gamma\big),
\label{eq:W-pushforward}
\end{equation}
which plays the role of \eqref{eq:whiten}.  As in Section \ref{sec:ProofOfEntropicGCI}, set $T_i:=\Sigma_0^{-1/2}\Sigma_i^{1/2}$, so that
$T_iT_i^*\succeq\Id$ and $\Sigma_i^{1/2}T_i^{-1}=\Sigma_0^{1/2}$. Let
$\nu_i:=(\Sigma_i^{-1/2})_\#\mu_i$, which is centered with finite second moments,
and by \eqref{eq:W-pushforward}, $W_2(\nu_i,\gamma)=W_{2,\Sigma_i}(\mu_i,\gamma_{\Sigma_i})$.
Let $\varphi_i$ and $H_i$ be the Brenier potential of $\nu_i$ and the associated
function above.

\vskip1ex

\noindent{\bf Strongly convex potentials.} Assume first that for some $\varepsilon>0$ each
$\varphi_i-\frac\varepsilon2|x|^2$ is convex, so that $H_i\succeq\varepsilon\Id$.
Consider the system, for $t\in[0,1)$ and $i=1,\dots,m$,
\begin{equation}
dY^i_t = C^i_t\,dB_t + \big(\Id-C^i_t(C^i_t)^*\big)^{1/2}dB^i_t,\qquad Y^i_0=0,
\label{eq:W2-system}
\end{equation}
driven by independent Brownian motions $B,B^1,\dots,B^m$, with
\[
H^i_t := H_i(t,Y^i_t),\qquad A_t := A(H^1_t,\dots,H^m_t),\qquad
C^i_t := (H^i_t)^{-1}T_i^{-1}A_t,
\]
where $A(\cdot)$ is the continuous selection of Lemma~\ref{lem:matrix} for the matrices $T_i$ above.
Since $A_t^2\preceq T_i(H^i_t)^2T_i^*$, we have
$C^i_t(C^i_t)^*=(H^i_t)^{-1}T_i^{-1}A_t^2(T_i^{-1})^*(H^i_t)^{-1}\preceq\Id$, so each
$C^i_t$ is a contraction.

\begin{itemize}
\item \emph{Existence.} The coefficients of \eqref{eq:W2-system} are continuous and
bounded on $[0,1)\times\R^{nm}$ and there is no drift, so by classical weak
existence results \cite[Ch.~IV]{IW}, \eqref{eq:W2-system} has a weak solution on $[0,1)$.
That is, on some filtered probability space, $B,B^1,\dots,B^m$ are
$(\mathcal F_t)$-Brownian motions and the $Y^i$ are adapted.

\item \emph{Each $Y^i$ is a Brownian motion.} By L\'evy's characterization,
$Y^i=\int C^i\,dB+\int(\Id-C^iC^{i*})^{1/2}dB^i$ is an $(\mathcal F_t)$-Brownian
motion on $[0,1)$, and it extends to $[0,1]$ with $Y^i_1:=\lim_{t\to1}Y^i_t$ and
$\mathcal F_1:=\bigvee_{t<1}\mathcal F_t$. By
Lemma~\ref{lem:brenier}, $X^i_1:=\nabla\varphi_i(Y^i_1)\sim\nu_i$, and since
$H^i_tC^i_t=T_i^{-1}A_t$,
\[
X^i_1=\int_0^1H^i_t\,dY^i_t=\int_0^1T_i^{-1}A_t\,dB_t
+\int_0^1H^i_t\big(\Id-C^i_tC^{i*}_t\big)^{1/2}dB^i_t.
\]
Hence $Z^i:=\Sigma_i^{1/2}X^i_1\sim\mu_i$, and since $\Sigma_i^{1/2}T_i^{-1}=\Sigma_0^{1/2}$,
\[
Z^i=\int_0^1\Sigma_0^{1/2}A_t\,dB_t
+\int_0^1\Sigma_i^{1/2}H^i_t\big(\Id-C^i_tC^{i*}_t\big)^{1/2}dB^i_t.
\]
Since $\Sigma_0^{1/2}A_t=\Sigma_i^{1/2}H^i_tC^i_t$, both integrands have norm at most
$\|\Sigma_i^{1/2}\|_{\mathrm{op}}\|H^i_t\|$, and
$\int_0^1\E\|H^i_t\|^2dt=\E|X^i_1|^2<\infty$.
\end{itemize}

Let $\bar A_t:=\E[A_t\mid\mathcal F^B_t]$ and $W:=\Sigma_0^{1/2}\int_0^1\bar A_t\,dB_t$.
By Lemma~\ref{lem:proj}, $W=\E[Z^i\mid\mathcal F^B_1]$ for every $i$, so $\omega:=\Law(W)\cx\mu_i$.
Moreover $(\Sigma_0^{-1/2})_\#\omega=\Law(\int_0^1\bar A_t\,dB_t)$, and
$B_1=\int_0^1\Id\,dB_t\sim\gamma$ lives on the same space. So by
\eqref{eq:W-pushforward}, It\^o's isometry, conditional Jensen, Lemma \ref{lem:matrix} and
Lemma~\ref{lem:brenier},
\begin{align*}
W_{2,\Sigma_0}^2(\omega,\gamma_{\Sigma_0})
&\le\E\Big|\int_0^1(\bar A_t-\Id)\,dB_t\Big|^2
=\int_0^1\E\|\Id-\bar A_t\|^2dt
\le\int_0^1\E\|\Id-A_t\|^2dt\\
&\le\sum_{i=1}^m\int_0^1\E\|\Id-H^i_t\|^2dt
=\sum_{i=1}^mW_2^2(\nu_i,\gamma)
=\sum_{i=1}^mW_{2,\Sigma_i}^2(\mu_i,\gamma_{\Sigma_i}).
\end{align*}

We point out that this step parallels inequality \eqref{eq:NormInequalityStoch} in the proof of Theorem \ref{thm:main}, with the key difference being that a change of martingale representation gives an inequality that integrates to squared Wasserstein distance instead of relative entropy.

\vskip1ex
\noindent{\bf General measures.} For $\varepsilon>0$ let
$\nu_i^\varepsilon:=(\nabla\varphi_i+\varepsilon\Id)_\#\gamma$, which is centered with
finite second moments, and whose Brenier potential
$\varphi_i+\frac\varepsilon2|x|^2$ satisfies the assumption above. Then
\[
W_2^2(\nu_i^\varepsilon,\gamma)=\E|\nabla\varphi_i(Z)-(1-\varepsilon)Z|^2
\xrightarrow[\varepsilon\to0]{}W_2^2(\nu_i,\gamma),
\]
and $W_2^2(\nu_i^\varepsilon,\nu_i)\le\varepsilon^2n$. Put
$\mu_i^\varepsilon:=(\Sigma_i^{1/2})_\#\nu_i^\varepsilon$, which is centered with
$\mu_i^\varepsilon\to\mu_i$ in $W_2$, and let $\omega^\varepsilon$ be given by the
previous case for $(\mu_i^\varepsilon)_i$. The second moments of $\omega^\varepsilon$ are
bounded, since $W_{2,\Sigma_0}(\omega^\varepsilon,\gamma_{\Sigma_0})$ is, so along a
subsequence $\omega^\varepsilon\to\omega$ weakly and
$\int\phi\,d\omega^\varepsilon\to\int\phi\,d\omega$ for every Lipschitz $\phi$.
For Lipschitz convex $\phi$,
$\int\phi\,d\omega=\lim\int\phi\,d\omega^\varepsilon\le\lim\int\phi\,d\mu_i^\varepsilon=\int\phi\,d\mu_i$.
By lower semicontinuity of $W_{2,\Sigma_0}(\cdot,\gamma_{\Sigma_0})$ under weak
convergence,
\[
W_{2,\Sigma_0}^2(\omega,\gamma_{\Sigma_0})
\le\liminf_{\varepsilon\to0}W_{2,\Sigma_0}^2(\omega^\varepsilon,\gamma_{\Sigma_0})
\le\lim_{\varepsilon\to0}\sum_iW_{2,\Sigma_i}^2(\mu_i^\varepsilon,\gamma_{\Sigma_i})
=\sum_iW_{2,\Sigma_i}^2(\mu_i,\gamma_{\Sigma_i}).
\qquad\qed
\]

\section{Closing Remarks}\label{sec:Remarks}
Beyond the applications discussed in Section \ref{sec:GaussCodimension},  we note that Theorem~\ref{thm:W2} touches a few other lines of work. First, the process of Lemma~\ref{lem:brenier} is the
\emph{Bass martingale} started from $\delta_0$: Brownian motion pushed through the
gradient of a convex function and conditioned along the heat flow, a construction
going back to Bass's solution of the Skorokhod embedding problem~\cite{Bass}.  In the martingale Benamou--Brenier problem of Backhoff-Veraguas, Beiglb\"ock,
Huesmann and K\"allblad~\cite{BBHK}, one maximizes $\E\int_0^1\tr\sigma_t\,dt$ over
martingales $M_t=M_0+\int_0^t\sigma_s\,dB_s$ with prescribed initial and terminal laws,
and under an irreducibility condition the optimizers are Bass martingales~\cite{BBST}.  Started from
a Dirac mass, this is equivalent to minimizing
$\E|M_1-B_1|^2=\int_0^1\E\|\sigma_t-\Id\|^2dt$, and Lemma~\ref{lem:brenier} records that the minimum
is $W_2^2(\nu,\gamma)$. Second, the left-hand side of Theorem~\ref{thm:W2} is a projection in the
convex order: with $\Sigma_i=\Id$, it bounds
$\inf\{W_2^2(\omega,\gamma):\omega\cx\mu_i,\ i=1,\dots,m\}$, the squared distance from
$\gamma$ to the intersection of the convex-order lower sets of the $\mu_i$. For a
single constraint, $\inf_{\eta\cx\mu}W_2^2(\nu,\eta)$ is the barycentric weak
transport cost of Gozlan, Roberto, Samson and Tetali~\cite{GRST}, whose optimizers
are described by the Brenier--Strassen theorem of Gozlan and Juillet~\cite{GJ}; see
also~\cite{BBP,ACJ}. Theorem~\ref{thm:W2} bounds the corresponding projection onto several
constraints at once by the sum of the unconstrained distances, and Corollary~\ref{cor:distance} is
its geometric shadow for projections onto convex sets. We are not aware of results
of this type for multiple convex-order constraints, nor of a counterpart for
relative entropy beyond Theorem~\ref{thm:main}, to which we now turn.

It turns out that Theorem~\ref{thm:main} is formally equivalent to the Gaussian correlation inequality for
centered convex sets~\cite{NT}, applied in all dimensions (the untilted set version of \eqref{eq:GCI}). One direction is
Corollary~\ref{cor:tilted}. For  the converse,   let $Z_1,\dots,Z_N$ be i.i.d.\ $\gamma$, put $\bar Z=\frac1N\sum_jZ_j$, and
note that $\bar Z$ is independent of the recentered sample $(Z_j-\bar Z)_{j\le N}$. Fix
centered $\mu_1,\dots,\mu_m$ with finite entropy, $\delta>0$, and a finite family
$\mathcal F$ of convex functions with Lipschitz constants at most $L$. Let
\[
S_i=\Big\{z = (z_1, \dots, z_N) \in(\R^n)^N:\ \tfrac1N\textstyle\sum_j\varphi(z_j-\bar z)\le\int\varphi\,d\mu_i+\delta
\ \ \forall\varphi\in\mathcal F\Big\}.
\]
Each $S_i$ is closed and convex, being an intersection of sublevel sets of convex functions of
$z$. It is invariant under the diagonal translations $z\mapsto z+(b,\dots,b)$ and under
permutations. Since $S_i$ depends only on the recentered sample, which is independent of
$\bar Z$, exchangeable, and sums to $0$, its Gaussian barycenter is $0$. Hence, for $Z = (Z_1, \dots, Z_N)$,  the centered
Gaussian correlation inequality~\cite{NT} in $\R^{nN}$ gives
\[
\mathbb{P}\Big(Z\in\textstyle\bigcap_iS_i\Big)\ \ge\ \textstyle\prod_i\mathbb{P}(Z\in S_i).
\]
For the asymptotics, fix $\eta<\delta/L$. By independence,
$\mathbb{P}(Z\in A)=\mathbb{P}(Z\in A\mid|\bar Z|\le\eta)$ for each of these events $A$, and on
$\{|\bar Z|\le\eta\}$ the recentered and uncentered statistics
$\frac1N\sum_j\varphi(Z_j)$ differ by at most $L\eta$. Cram\'er's theorem for the finitely many
statistics $\big(\frac1N\sum_j\varphi(Z_j)\big)_{\varphi\in\mathcal F}$ and $\bar Z$ then gives
\[
\liminf_N\tfrac1N\log\mathbb{P}(Z\in S_i)\ge-D(\mu_i\|\gamma),
\]
since $\mu_i$ is centered. It also gives
\[
\limsup_N\tfrac1N\log\mathbb{P}\Big(Z\in\textstyle\bigcap_iS_i\Big)\le
-\inf\Big\{D(\omega\|\gamma):\ \int\varphi\,d\omega\le\int\varphi\,d\mu_i+\delta+L\eta\ \ 
\forall\varphi\in\mathcal F,\ \forall i\Big\}.
\]
So the infimum is at most $\sum_iD(\mu_i\|\gamma)$. Let $\delta,\eta\to0$, and let
$\mathcal F$ increase through a countable family of maxima of finitely many affine functions,
which determines $\le_{\rm cx}$. Lower semicontinuity of $D(\cdot\|\gamma)$ and compactness of
its sublevel sets then give $\omega$ with $\omega\le_{\rm cx}\mu_i$ for all $i$ and
$D(\omega\|\gamma)\le\sum_iD(\mu_i\|\gamma)$, which is Theorem~\ref{thm:main} with all covariances equal to $\Id$. A similar argument invoking the general-covariance form of~\cite{NT} gives the
version with nonidentical covariances.
 
 Although Theorem~\ref{thm:main} is thus equivalent to the Gaussian correlation inequality
for centered convex sets, its form appears to be new. Entropic formulations of functional
inequalities, as in the Brascamp--Lieb theory and its forward--reverse extensions,
typically constrain marginals or couplings \cite{CCE, LCCV, CL}. Here the constraint is minoration in the convex
order. This is natural from the point of view of duality: restricting a functional
inequality to log-concave inputs corresponds, in its entropic dual, to replacing equality
of laws by convex-order minoration, since convex functions are precisely the test
functions dual to log-concavity. This suggests a broader class of entropy inequalities
involving convex-order minorants, dual to functional inequalities for log-concave
functions. The inverse and forward-reverse Brascamp--Lieb inequalities for log-concave inputs
of~\cite{NT-Leg,NT, MNT26} are natural candidates for such formulations.

On the side of proofs, the approach of~\cite{NT} goes through the inverse Brascamp--Lieb inequality, a theory of
lower bounds for multilinear forms with Gaussian kernels developed by Chen, Dafnis and Paouris~\cite{CDP} and by Barthe and
Wolff~\cite{BW}. Milman~\cite{Milman} observed that Royen's inequality follows from
Nakamura and Tsuji's centered Gaussian saturation principle for inverse Brascamp--Lieb
inequalities with even log-concave inputs~\cite{NT-Leg}, and~\cite{NT} extended this
approach to centered convex sets. Compared with that approach,  the argument in the present paper is short and self-contained. It gives a new proof of the
Gaussian correlation inequality for centered convex sets, and hence of Royen's
inequality~\cite{Royen} for symmetric ones. It also adds a new device to the stochastic
approach to functional inequalities: F\"ollmer processes driven by state-dependent nonlinearly coupled 
Brownian motions, with a common minorant obtained by projecting onto the shared noise.  This approach is quite flexible; swapping the F\"ollmer martingales for the Bass martingales induced by the Brenier maps yielded a Wasserstein analogue, which paved the way for our development of Gaussian codimension for convex sets.

\vskip2ex

\noindent{\bf Acknowledgement.} The author thanks Nathael Gozlan, who asked whether a Wasserstein analog of Theorem \ref{thm:main} could be established.  This question directly inspired Theorem \ref{thm:W2}.

\vskip2ex

\noindent{\it Use of artificial intelligence.} The author worked with Claude Opus 5.5 (Anthropic) to write this paper.  It was the author's idea to consider the entropic inequality dual to the functional inequality of Corollary \ref{cor:tilted}, and give a stochastic proof along the lines of the one presented here.  Motivated by a question of N.~Gozlan, it  was also the author's idea to use the Bass martingale representation generated by the Brenier map to prove Theorem  \ref{thm:W2}, using   It\^o's isometry in conjunction with Lemma \ref{lem:matrix}.  Claude helped to proofread and improve the arguments, developed the proof of Lemma \ref{lem:matrix} as given, and was used to aid writing, editing, and reviewing literature.  Claude also helped to identify Rothvoss's algorithm as an example that could demonstrate utility of Gaussian codimension. The author takes  responsibility for the content of this paper.

\end{document}